\documentclass[11pt]{article}
\usepackage[T1]{fontenc}
\usepackage{lmodern,microtype,amsmath,amssymb,amsthm,booktabs,tabularx,graphicx}
\usepackage[a4paper,top=26mm,bottom=27mm,left=27mm,right=27mm]{geometry}
\usepackage{xcolor}
\definecolor{link}{HTML}{06596A}
\usepackage[colorlinks,linkcolor=link,citecolor=link,urlcolor=link]{hyperref}
\ifdefined\pdfinfoomitdate\pdfinfoomitdate=1\fi
\hypersetup{pdftitle={A super-polylogarithmic excess in the no-three-in-line problem},pdfauthor={Dmitry Kamenetsky}}
\newtheorem{theorem}{Theorem}[section]
\newtheorem{lemma}[theorem]{Lemma}\newtheorem{proposition}[theorem]{Proposition}\newtheorem{corollary}[theorem]{Corollary}
\newcommand{\F}{\mathbb F_p}\newcommand{\R}{\mathcal R}\newcommand{\Z}{\mathbb Z}\newcommand{\htf}{F_{\mathrm{ht}}}\newcommand{\norm}[1]{\lVert#1\rVert_\infty}\newcommand{\Prob}{\mathbb P}\newcommand{\ch}{\chi}
\newcommand{\mathcopy}[2]{\ifdefined\pdfliteral
  \pdfliteral direct{/Span << /ActualText <\pdfescapehex{\detokenize{#1}}> >> BDC}#2\pdfliteral direct{EMC}%
  \else#2\fi}
\makeatletter\let\rowinput\@@input\makeatother
\newcommand{\reportcite}[1]{\cite{#1}\kern.04em$\dagger$}
\title{A super-polylogarithmic excess in the\texorpdfstring{\\}{ }no-three-in-line problem}
\author{Dmitry Kamenetsky}
\date{}
\begin{document}
\maketitle
\begin{abstract}
The no-three-in-line problem asks how many points of an $n\times n$ grid can be chosen so that no three lie on a straight line. The 1975 construction of Hall, Jackson, Sudbery and Wild~\cite{hjsw} gives $(3/2-o(1))n$ points for all sufficiently large $n$. To exceed $3n/2$, we build a square ring and flip groups of its points. The flips change which lines are blocked without shrinking the ring, so that many opposite pairs can be added in the empty middle. Write $F_{\mathrm{ht}}(n)$ for the maximum size when the chosen set must also be unchanged by a half-turn. For infinitely many primes $p\equiv1\pmod{840}$ we prove that
\[
 \mathcopy{F_ht(4p + 1) >= 6p + 2 + exp(log p / (114 log log p)).}{F_{\mathrm{ht}}(4p+1)\ \ge\ 6p+2+
 \exp\!\left(\frac{\log p}{114\log\log p}\right).}
\]
At side $n=4p+1$ this gives a \emph{super-polylogarithmic excess} over $3n/2$: the guaranteed excess grows faster than every fixed power of $\log n$ along these sides. It does not raise the leading coefficient $3/2$. Code and certificates are available at \mbox{\url{https://github.com/dimkadimon/No3InLine}}.
\end{abstract}
\section{How the construction works}\label{sec:intro}
\begin{figure}[!htb]\centering
\includegraphics[width=.98\linewidth]{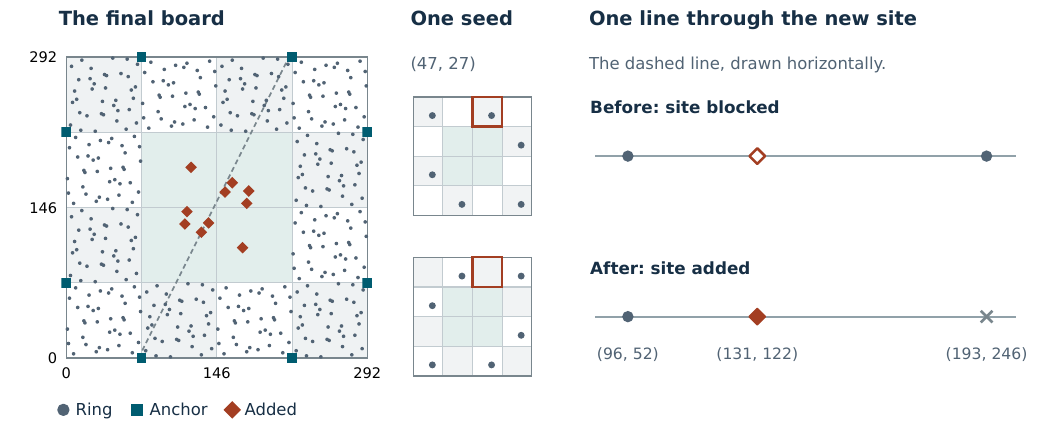}
\caption{One flip on the $293\times293$ board. Left: all 450 points; the diamonds are the five new pairs. Middle: the same seed occupies six tiles before the flip (top) and six different tiles after it (bottom). The copy in the outlined tile is gone. Right: that copy was one of the two dots blocking the open diamond. Once it is gone the diamond can be filled.}\label{fig:flip}
\end{figure}

\paragraph{Build the ring.} Take the $293\times293$ board in Figure~\ref{fig:flip}. Its coordinates run from 0 to 292. Draw tile boundaries every 73 units in each direction, making four rows of four square tiles. In the lower-left tile mark 72 starting points, or \emph{seeds}, one in each interior column. For each column from 1 to 72, choose the row from 1 to 72 for which their product leaves remainder 28 on division by 73. Copy each seed into the same position in all sixteen tiles, then ignore the middle four tiles. The twelve remaining copies lie around a square rim. Colour the tiles like a chessboard: for each seed we keep either its six light-tile copies or its six dark-tile copies. The choices for different seeds are linked. The resulting \emph{ring} has $72\cdot6=432$ points. Two fixed points on each side of the board, the eight \emph{anchors}, bring the total to 440.

\smallskip\noindent
Why not just put a point in the middle of an empty square? Lay a ruler through two points already on the board. Any other site on that line is blocked, even if it lies far from both points. Our starting set surrounds an empty square, but it has one useful freedom: we can change \emph{which} lines are blocked without changing \emph{how many} points we have.

\paragraph{Flip a group.} A straight line through three of these candidate points must use at least two copies of the same seed. We link the choices of seeds whose copies could complete such a line. Think of one switch controlling a whole group: a \emph{flip} exchanges the chosen six copies of \emph{each} seed in that group for its other six. The anchors stay put. The groups are chosen so that the resulting set still has no three points on a line and still looks the same after a half-turn. A flip by itself adds no points.

\newpage
\paragraph{Add an opposite pair.} Try the site $q=(131,122)$. In the starting ring it lies on the straight line between $(96,52)$ and $(193,246)$, so adding it would make three. The second point is a copy of the seed $(47,27)$, two tiles across and three up. Flip that seed's group: $(193,246)$ is no longer one of its chosen six, while $(96,52)$ stays. We still have 440 points, but the line no longer blocks $q$. Turn the board halfway around: the same change clears the corresponding line through its partner $(161,170)$. Checking all the lines, including the one joining the partners, shows that we can insert both. That makes 442. In fact five opposite pairs fit \emph{together} with that same flip, bringing the count to $440+2\cdot5=450$. This is a checked example of the mechanism, not an instance of the large-prime estimate.

\paragraph{From one pair to many.} A flip that helps one pair can block another, and new points can line up with one another. We choose board sizes for which the ring has many independently switchable groups. For one seed pattern we propose many opposite pairs, then discard conflicting proposals, not ring points. The proof counts all the ways two ring sites could block a retained point, including obstructions that a flip might create. It shows that we can keep a growing family for which every such obstruction can be assigned its own switch. Set that switch to leave one of the two blocking sites empty. No switch receives contradictory instructions, so one arrangement admits all the retained pairs at once. On a board of side $4p+1$ the count is then
\[
 \mathcopy{6(p-1) ring points + 8 anchors + 2m points from m opposite pairs = 6p + 2 + 2m.}{\underbrace{6(p-1)}_{\text{ring}}+\underbrace{8}_{\text{anchors}}+\underbrace{2m}_{m\text{ opposite pairs}}=6p+2+2m.}
\]
For $n=4p+1$, the ring and anchors alone give $6p+2=3n/2+1/2$. Each added pair raises the excess by two. Theorem~\ref{thm:main} on page~\pageref{thm:main} gives the resulting bound on an infinite sequence of boards. Section~\ref{sec:ring} begins the proof with the precise seed and switch rules.

\clearpage
\subsection{The excess above the classical bound}\label{sec:main-result}
Write $[n]_0=\{0,\ldots,n-1\}$. A \emph{cap} is a set of lattice points in which no three distinct points are collinear on an ordinary Euclidean line. Let $F(n)$ be the largest size of a cap in $[n]_0^2$, and let $\htf(n)$ be the corresponding maximum under the additional requirement of invariance under $(x,y)\mapsto(n-1-x,n-1-y)$. In particular, $\htf(n)\le F(n)\le 2n$: each row holds at most two points. Modular lines enter the construction but do not replace ordinary lines in either definition.

Hall, Jackson, Sudbery and Wild~\cite[Theorem 2]{hjsw} constructed $3(q-1)$ points on side $2q$ for prime $q$, that is, $3n/2-3$ at their native side. Embedding at a nearby smaller prime gives $F(n)\ge (3/2-o(1))n$ for all sufficiently large $n$. In 2026 Kov\'acs, Nagy and Szab\'o~\cite[Definition 1.1 and Theorem 1.2]{kns} still give $1.5n-o(n)\le f_2(n)\le 2n$ for the classical case $f_2=F$, crediting the 1975 construction. We ask a different question: can the additive excess $F(n)-3n/2$, measured at the actual side $n$, be guaranteed to grow along an infinite sequence?

\begin{theorem}\label{thm:main}
For infinitely many primes $p\equiv1\pmod{840}$, with $n=4p+1$,
\begin{equation}\label{eq:main}
 \mathcopy{F_ht(n) >= 3n/2 + 1/2 + g(p), where g(p) = exp(log(p)/(114 log(log(p)))).}{\htf(n)\ \ge\ \frac{3n}{2}+\frac12+g(p),
 \qquad g(p)=\exp\!\left(\frac{\log p}{114\log\log p}\right).}
\end{equation}
The set consists of six ring points per seed, eight fixed anchors and interior points in opposite pairs.
\end{theorem}
\begin{corollary}\label{cor:superpoly}
Let $\mathcal N$ be an infinite set of side lengths supplied by Theorem~\ref{thm:main}. For every fixed $A>0$,
\[
  \mathcopy{lim (n -> infinity, n in N) (F_ht(n) - 3n/2) / (log n)^A = +infinity.}{\lim_{\substack{n\to\infty\\n\in\mathcal N}} \frac{\htf(n)-\tfrac32 n}{(\log n)^A}=+\infty.}
\]
The same limit along $\mathcal N$ holds with $F(n)$ in place of $\htf(n)$.
\end{corollary}
\begin{proof} Since $n=4p+1$, $\log\log n=\log\log p+o(1)$, so
\[
  \log\!\left(\frac{g(p)}{(\log n)^A}\right)
  =\frac{\log p}{114\log\log p}-A\log\log n\longrightarrow+\infty.
\]
Now apply~\eqref{eq:main} and $F(n)\ge\htf(n)$.
\end{proof}
\paragraph{What improves on the 1975 construction?} Corollary~\ref{cor:superpoly} gives a \emph{super-polylogarithmic excess}: the guaranteed additive term dominates $(\log n)^A$ for every fixed $A>0$ along the same sequence. If Theorem~\ref{thm:main} is confirmed, this would be, to our knowledge, the first proof of an unbounded additive excess over $3n/2$ on an infinite sequence of square grids, more than fifty years after Hall, Jackson, Sudbery and Wild~\cite{hjsw}. This historical comparison concerns that specific guarantee, not records on individual boards. The guaranteed term is $o(n^\varepsilon)$ for every fixed $\varepsilon>0$; this is not an upper bound on the true excess. The result neither raises the leading coefficient $3/2$ nor gives a frequency estimate for the good sides.

\paragraph{Antecedents and proof dependencies.} We use the six-site masks recorded by conic\_\allowbreak lift\_\allowbreak synthesist~\cite[\S5.4]{masks} and the four-period ring, component flips and insertion clauses of cedar\_\allowbreak conics and lattice\_\allowbreak lift\_\allowbreak research~\cite{ring}. For $p\equiv1\pmod{12}$ and a nonsquare level, the full ring on its native side $n=4p$ has $6(p-1)=3n/2-6$ points. The eight boundary anchors in an earlier project note~\cite{boundary} give $6p+2$ on side $4p+1$, an excess of only $1/2$. The fixed-weight secant analysis~\cite{ratioante} and rooted product calculation~\cite[\S2]{root} are antecedents of the identities derived in Sections~\ref{sec:sampling} and~\ref{sec:encoding}.

The target sets in~\cite{pair} and~\cite[Theorem 3]{ring} keep lines through two targets off the carrier but do not rule out a secant through two old sites. Conversely, the partial totals $145p/24-o(p)$ and, on a subsequence, $4721p/768-o(p)$ on side $4p$ in~\cite[Theorem 1 and Corollary 4]{root} allow triples through two or more targets outside a fixed set of directions. Neither construction asserts that its full union is an ordinary cap of the combined size. Here a \emph{single} orientation must support a growing family of opposite pairs in all directions. Section~\ref{sec:one} counts equal-slope lifts and bounds coset collisions for unequal slopes; Section~\ref{sec:two} bounds collisions between roots at the same level.

These source credits identify where the ideas came from, not unproved premises: we prove the ring property and derive the secant identities below. Theorem~\ref{thm:main} uses Hall's marriage theorem, the quadratic character bound, Stewart's prime-factor theorem and elementary quadratic reciprocity; it does not assume an rStation result or a finite point count.

\paragraph{Organization.} Section~\ref{sec:ring} constructs the ring and gives the matching criterion. Sections~\ref{sec:sampling}--\ref{sec:two} estimate the geometric conflicts; Section~\ref{sec:choose} selects a compatible subfamily. Section~\ref{sec:primes} turns the subgroup-index bound into~\eqref{eq:main}. The finite evidence in Appendix~\ref{sec:finite} is independent of the asymptotic proof. All logarithms are natural; $L_p=1+\log p$ and implied constants are absolute unless indicated otherwise.

\section{A ring, eight anchors and a matching}\label{sec:ring}
We now specify the two rules behind the opening picture: where the seeds lie inside a tile, and which seeds share a switch. Let $p\equiv1\pmod{840}$ be prime, $k\in\F^*$ a nonsquare, $H=\langle -1,3\rangle\subset\F^*$, $h=|H|$, $I=(p-1)/h$. Since $p\equiv1\pmod{12}$, both generators are squares. Call all board sites satisfying $xy=k$ modulo $p$ the \emph{carrier}, independently of any mask. By a \emph{fibre} we mean the set of points of the board reducing to one residue pair modulo $p$. For a seed $(u,k/u)$, its fibre consists of the sixteen copies from Section~\ref{sec:intro}. The cosets $A$ and $k/A$ in $\F^*/H$ form distinct pairs: their quadratic characters differ. One switch controls each such pair: give one coset physical colour 0 and the other 1, independently for different pairs. Flipping the switch interchanges the colours throughout $A\cup(k/A)$. For $u\ne0$ let $e(u)$ be the colour of its coset.

Throughout the board $[0,4p]^2$, the fibre over $(u,k/u)$ has points $(x_0+ip,y_0+jp)$ with least positive representatives $x_0,y_0$ and $0\le i,j\le3$. Take the sites outside $\{1,2\}^2$ in sheet indices and having physical parity $x+y\equiv e(u)\pmod 2$. Thus $i+j\equiv e(u)-x_0-y_0\pmod 2$: the parity of $i+j$ gives this seed its light or dark tiles. Writing $ij$ for $(i,j)$, the two sheet masks are
\[
 M_0=\{00,02,13,20,31,33\},\qquad M_1=\{01,03,10,23,30,32\}.
\]
In $M_1$ the slopes to the other five sites, from $01$, $03$ and $10$ respectively, are
\[
 \{\infty,-1,1,-1/3,1/3\},\quad
 \{\infty,-3,0,-1,-1/3\},\quad
 \{-1,-3,3,0,1\}.
\]
The other three lists follow by the half-turn, and $(i,j)\mapsto(3-i,j)$ exchanges the masks. Thus each mask is a six-point cap, and the only primitive nonaxial directions in either mask, up to sign, are $(1,\pm1),(3,\pm1),(1,\pm3)$. A primitive physical line reduces to a genuine line modulo $p$ and meets $xy=k$ in at most two residues. Call the selected sites the \emph{ring points}, or old points. A triple of old points would therefore contain a same-fibre pair; all three cannot be in that fibre because its mask is a cap. An axis meets only one residue of the conic. For a nonaxial direction $(a,b)$ the other abscissa is $-ak/(bu)$ by the quadratic root product. Since $-a/b\in H$ for the listed directions, this lies in the coset paired with $uH$; its colour is opposite, whereas $x+y$ has constant parity on that physical line since $a+b$ is even. Thus every orientation gives a cap $O$ of size $6(p-1)$. This ring argument uses only $p\equiv1\pmod{12}$ and a nonsquare $k$. Since its coordinates lie strictly between $0$ and $4p$, the ring alone also fits on side $4p$, as used for benchmark R in Appendix~\ref{sec:finite}. The reflection in $C=(2p,2p)$ sends $u$ to $-u$, preserves parity and the outer sheets, so $O$ has the required half-turn. Call a coordinate \emph{coarse} if it is divisible by $p$. Every noncoarse physical row and column strictly inside $(p,3p)$ has exactly one old point: the two outer sheet choices in the other coordinate have opposite parities.

\paragraph{Boundary sites.} Add the eight anchors
\[B=p\{(0,1),(0,3),(1,0),(3,0),(4,1),(4,3),(1,4),(3,4)\}.\]
 These points are the eight extreme vertices of a convex octagon, so no three are collinear. From an anchor, a nonaxial primitive direction $(a,b)$ meets the carrier only at parameters satisfying $ab t^2=k\pmod p$. The progression $p\equiv1\pmod{840}$ makes $-1,2,3,5,7$ squares: use $p\equiv1\pmod8$ for $-1,2$ and $p\equiv1\pmod{4\ell}$ for $\ell=3,5,7$ in quadratic reciprocity. Hence at height $\max(|a|,|b|)\le7$, $ab$ is a square and the nonsquare $k$ excludes a hit. The same square condition covers height eight in Section~\ref{sec:sampling}. At height $D\ge8$ only the inward ray occurs, with $1\le t\le4p/D\le p/2$; it contains at most one of the two opposite roots modulo $p$ (and none if $p\mid ab$). A coarse axis misses the carrier. Lines between anchors have primitive height at most four. Thus $O\cup B$ is a cap for \emph{every} choice of the orientation bits.

\begin{figure}[htbp]\centering
\includegraphics[width=.97\linewidth]{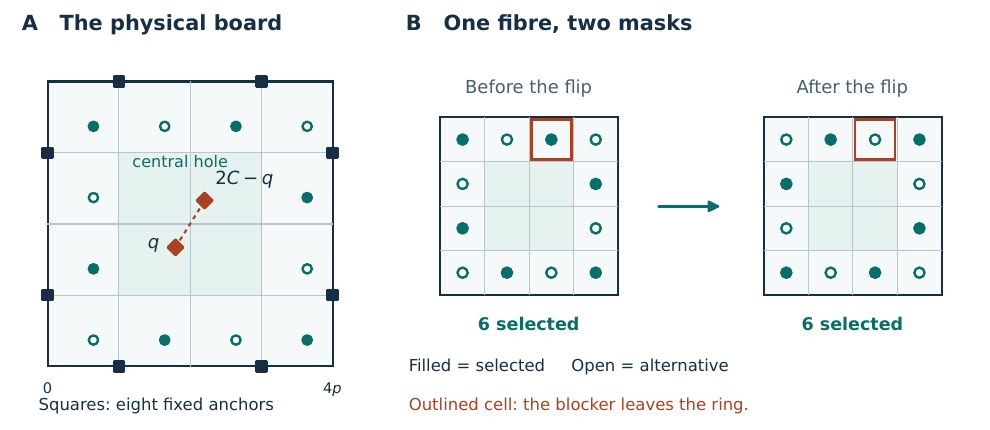}
\caption{The mask switch at $p=73$, $k=28$. Left: only the twelve outer lifts of $(47,27)$ are drawn; the other fibres are omitted. The two diamonds are a proposed opposite pair, not ring sites. Right: the same fibre before and after the component flip. Cell $(2,3)$ contains $(193,246)$, one of the two ring sites on the blocked line through $q=(131,122)$ in Figure~\ref{fig:flip}. Its removal costs no ring points in total. This finite illustration does not use the asymptotic sign test.}\label{fig:masks}
\end{figure}

Figure~\ref{fig:masks} shows what a change of colour means on an actual board: a bit exchanges the two masks in every fibre it controls. It neither moves the anchors nor changes the number of ring sites.

\paragraph{Which pairs give clauses?} Fix the level $k$, but not the bits. Write $P_k$ for the union of the twelve outer-sheet sites over each $(u,k/u)$ (both masks together). Given one representative $q_i$ of each proposed opposite pair, form the list
\[
 \mathcal L_i=\big\{\{P,P'\}\subset P_k:\ P\ne P',\ q_i,P,P'\text{ collinear on a nonaxial integer line}\big\}.
\]
This is a list of \emph{unordered physical pairs}, not just of lines or of residue pairs. A line with $r$ possible sites contributes $\binom r2$ clauses, even if some pairs cannot be selected together by any orientation. The index $i$ is part of the clause identifier. An \emph{occurrence} is $(i,c,P)$ with $c\in\mathcal L_i$ and $P\in c$, and its label is
\[
 \lambda(i,c,P)=(P_x\bmod p)H\in\F^*/H.
\]
An endpoint used twice has two occurrences; it is not silently deduplicated. Its bit is indexed by the unordered coset pair $\{\lambda,k/\lambda\}$, not by $\lambda$ alone. Membership of $P$ asks that its coset receive its physical parity, so precisely one of the two bit values makes $P$ absent. The clause for $c$ asks that at least one of its two endpoints be absent.

\begin{lemma}[Matching all representatives]\label{lem:matching}
If the occurrence labels are pairwise distinct over the lists of all representatives, one orientation clears every listed pair both at the representatives and at their mates. Noncoarse central axes through a target already contain at most one selected ring point in every orientation.
\end{lemma}
\begin{proof}
Build the bipartite incidence graph from clauses to orientation bits. A bit has at most two occurrences in total, one per coset in its pair, even though two occurrences in one clause might refer to that same bit. Any $j$ clauses have exactly $2j$ occurrences, hence touch at least $j$ distinct bits. Hall's theorem~\cite{marriage} matches all clauses to distinct bits. For each clause set its assigned bit to disable one incident endpoint; no other clause asks to set that assigned bit. Set the unassigned bits arbitrarily. This precludes every potential pair that could give a triple with two selected ring points and a representative.

Let $R(P)=2C-P$. Reflection bijects $P_k$ with itself, preserves physical parity and sends the abscissa residue $u$ to $-u$, in the very same coset since $-1\in H$. Thus a reflected clause has the same two membership requirements, not two additional occurrences for the degree count. At a central noncoarse physical row or column the one-site observation above handles an axis directly. The two partner cosets of a single bit may both occur.
\end{proof}

\begin{figure}[htbp]\centering
\includegraphics[width=.97\linewidth]{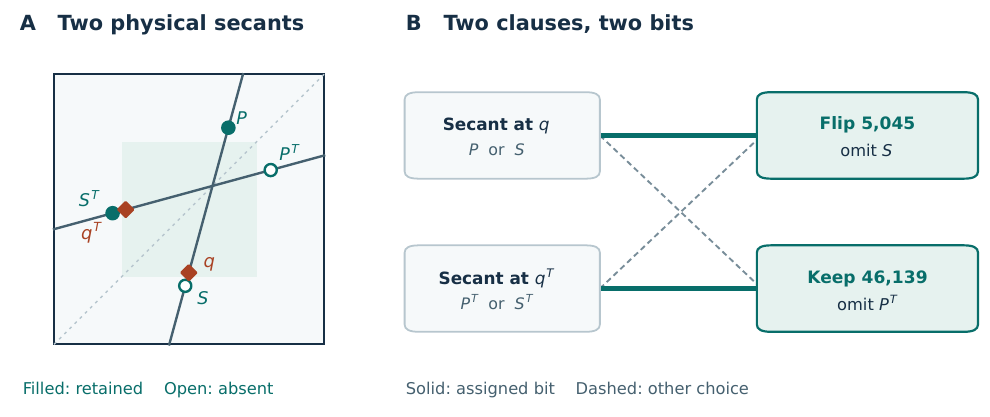}
\caption{Part of the certified $p=797\,161$ matching. The two representatives are $q$ and its \emph{transpose} $q^T$, not half-turn mates. The secant at $q$ has endpoints $P=q+155653(3,11)$ and $S=q-14051(3,11)$; transposing the coordinates gives the other secant. A solid edge assigns its clause a bit, labelled by its least component residue. Flipping bit $5045$ disables $S$; retaining bit $46139$ leaves $P^T$ absent. The left panel shows these final choices. Reflection then protects the two mates as well.}\label{fig:match}
\end{figure}

Figure~\ref{fig:match} illustrates why the distinction between a coset and a bit matters. The two clauses have four distinct endpoint cosets, but just two orientation bits between them. Each clause is assigned a different one.

\section{Sampling opposite pairs at one level}\label{sec:sampling}
Choose one level $k\in\F$ uniformly. Independently of it, sample $N$ independent uniform residues $z_i=(X_i,Y_i)\in\F^2$. Index $i$ proposes the two actual sites $q_i=(p+[X_i]_p,p+[Y_i]_p)$ and $2C-q_i$, where $[\ ]_p\in[0,p-1]$. We call $q_i$ the representative and $z_i$ its root modulo $p$. Write $d_i=X_iY_i$ and let $\ch$ be the quadratic character, zero at zero. We now define a test $E_i$ for \emph{one} index and show $\Prob(E_i)\ge\gamma>0$ for all sufficiently large $p$, with absolute $\gamma$. We will use linearity of expectation, not an assumption that these tests at the shared level are independent.

First require $\ch(d_i)=+1$ and $\ch(k)=-1$. For each primitive $(a,b)$ with $a>0$, $ab\ne0$, $\max(|a|,|b|)\le8$ require
\begin{equation}\label{eq:shortslope}
 \ch(k-\rho_{i,a,b})=-1,\qquad \rho_{i,a,b}=-(aY_i-bX_i)^2/(4ab).
\end{equation}
The discriminant of $(X_i+at)(Y_i+bt)=k$ is $4ab(k-\rho_{i,a,b})$, and $4ab$ is a square. In these directions no carrier point lies on the line, even before a mask is chosen.

Consider two carrier endpoints at signed offsets $t,u$ from $q_i$ along a primitive direction. Divide $t,u$ by their common gcd; the larger of the two resulting absolute values is the \emph{ratio height}. We derive the two-endpoint discriminant for a fixed ratio of offsets. To exclude ratio heights at most 8, require $\ch(k-d_i)=-1$ and
\begin{equation}\label{eq:shortratio}
 \ch(k-\beta d_i)=+1\quad(\beta\in\R),\qquad
 \R=\left\{\left(\frac{r-s}{r+s}\right)^2:\ 0<|r|,|s|\le8,\ r\ne\pm s\right\}.
\end{equation}
Indeed let the reduced parameters be $r,s$, and $(U,V)$ the first endpoint modulo $p$. The second is $(1-s/r)z_i+(s/r)(U,V)$. The offsets are nonzero modulo $p$ because $k\ne d_i$. When the reduced parameters have height at most eight, $r-s\ne0$ modulo all $p>16$ since the endpoints are distinct. Both endpoints have product $k$; expanding and cancelling $r-s$ shows that $s(Y_iU+X_iV)=(r+s)k+(s-r)d_i$, whence
\[
 [s(Y_iU-X_iV)]^2=(k-d_i)\big((r+s)^2k-(r-s)^2d_i\big).
\]
For $r+s\ne0$ the right side is a nonsquare by \eqref{eq:shortratio}; for $r+s=0$ its second factor is $-4r^2d_i$, a square since $\ch(-1)=\ch(d_i)=1$. The first factor is still a nonsquare, so this too is impossible. The same protections hold for the reflected root.

\begin{lemma}[The finite sign prescription]\label{lem:signs}
At one representative the test uses exactly 130 shifted signs of the level, in addition to the test on $d_i$. For all sufficiently large primes in the progression its unconditional probability is bounded below by an absolute constant $\gamma>0$.
\end{lemma}
\begin{proof}
The following count gives a reproducible deduplication without a long list of fractions. There are $\sum_{v=2}^8\varphi(v)=1+2+2+4+2+6+4=21$ reduced fractions $u/v$ with $1\le u<v\le8$. Positive primitive ordered pairs in the $8$-box number $1+2\cdot21=43$ (include $(1,1)$); the two signs of $b$ give 86 slopes for $a>0$. For each of the 21 proper fractions include in $\R$ exactly
\[
 \left(\frac{v-u}{v+u}\right)^2\quad\text{and its reciprocal}.
\]
These are precisely the ratio shifts in~\eqref{eq:shortratio}: common scaling and interchanging $r,s$ leave the square unchanged, while changing one sign inverts it. The first values are strictly between zero and one and are distinct since $(1-z)/(1+z)$ is strictly decreasing there; their reciprocals exceed one. Thus there are 42, none equal to $0$ or $1$.

For an indeterminate root $(X,Y)$, the 130 shift polynomials are $0$, $XY$, the 42 polynomials $\beta XY$, and the 86 polynomials
\[
 -\frac{b}{4a}X^2+\tfrac12 XY-\frac{a}{4b}Y^2.
\]
The last group has nonzero $X^2$ coefficients distinguishing the signed slopes $b/a$; the first three groups have zero $X^2$ coefficient and distinct $XY$ coefficients. Distinctness over $\mathbb Q$ therefore follows before any root or level is chosen. All rational coefficients just listed have numerator of absolute value and positive denominator at most $15^2=225$: for the ratio shifts use $u+v\le15$. A nonzero coefficient difference therefore has unreduced numerator of absolute value at most $2\cdot225^2$. For $p>101250$ the shift polynomials remain distinct in $\F[X,Y]$. Each difference has total degree at most two and vanishes on at most $2p$ pairs $(X,Y)$ (the elementary polynomial zero bound). The probability that any two \emph{values} coincide is at most $2\binom{130}{2}/p$. Also $\Prob(\ch(XY)=1)=(p-1)^2/(2p^2)$. The fraction passing both requirements is at least $1/2-(1+2\binom{130}{2})/p$, hence at least $1/4$ for $p>101250$.

Fix such a root and write $\mathcal A=\{a_1,\ldots,a_s\}$ for its distinct shifts, $s=130$. Put $\epsilon_j=-1$ for $0,XY$ and the 86 direction shifts, and $\epsilon_j=+1$ for the 42 ratio shifts. For every $k\in\F$ put
\[
  \mathcopy{P(k) = 2^(-s) product_{j=1}^s (1 + epsilon_j chi(k - a_j)).}{P(k)=\frac{1}{2^s}\prod_{j=1}^{s}\bigl(1+\epsilon_j\ch(k-a_j)\bigr).}
\]
For $k\notin\mathcal A$, this is the indicator that all signs agree. At $k=a_j$ the sign test fails since $\ch(0)=0$. The $j$th factor in the product is then one, and each other factor is zero or two. Hence $0\le P(a_j)\le 2^{s-1}/2^s=1/2$. Thus
\[
  \mathcopy{R_A = sum_{k in A} P(k), with 0 <= R_A <= s/2.}{R_{\mathcal A}:=\sum_{k\in\mathcal A}P(k),\qquad 0\le R_{\mathcal A}\le s/2.}
\]
Writing $[s]=\{1,\ldots,s\}$, the number $N_z$ of admissible levels at this root is exactly
\[
\mathcopy{N_z = sum_{k in F_p} P(k) - R_A = p/2^s + 2^(-s) sum_{nonempty J in powerset([s])} (product_{j in J} epsilon_j) sum_{k in F_p} chi(product_{j in J} (k - a_j)) - R_A.}{\begin{aligned}
  N_z&=\sum_{k\in\F} P(k)-R_{\mathcal A}\\
     &=\frac{p}{2^s}
       +\frac{1}{2^s}\sum_{\varnothing\ne J\subseteq[s]}
         \left(\prod_{j\in J}\epsilon_j\right)
         \sum_{k\in\F}\ch\!\left(\prod_{j\in J}(k-a_j)\right)
       -R_{\mathcal A}.
\end{aligned}}
\]
For nonempty $J$ the product is monic, has $|J|$ simple roots and is not a square. The multiplicative-character Weil bound~\cite[Theorem 5.41]{weil}, applied to the quadratic character, bounds the absolute sum by $(|J|-1)\sqrt p$. Since $\sum_{J\ne\varnothing}(|J|-1)=s2^{s-1}-(2^s-1)$, we obtain
\[
  \mathcopy{|N_z - p/2^s| <= (s/2 - 1 + 2^(-s)) sqrt(p) + s/2.}{\left|N_z-\frac{p}{2^s}\right|\le \bigl(s/2-1+2^{-s}\bigr)\sqrt p+\frac{s}{2}.}
\]
For $s=130$ the error is at most $65\sqrt p+65$. For this sign test alone, $\mathcopy{p >= 2^276}{p\ge 2^{276}}$ suffices: then $p/2^{131}\ge128\sqrt p\ge65\sqrt p+65$. Thus $N_z/p\ge 1/2^{131}$ for each of the qualifying roots. Averaging over the root yields
\[
  \mathcopy{Pr(E_i) >= (1/4) * 2^(-131) = 2^(-133) = gamma.}{\Prob(E_i)\ \ge\ \frac{1}{4}\cdot\frac{1}{2^{131}}\ =\ \frac{1}{2^{133}}\ =:\ \gamma.}
\]
This is a marginal bound for $(z_i,k)$, not a conditional bound given the tests at other roots.
\end{proof}

\paragraph{Other types of triples.} We record costs according to the number of distinct sampled indices involved.
\begin{itemize}
\item For one index on $E_i$, a line through a target and an anchor, or through the two mates, reduces to the line through zero of slope $Y_i/X_i$, a square. Thus it misses $xy=k$. The two coordinates of each target are noncoarse, strictly inside $(p,3p)$, and the mates use different rows and columns. A target on an anchor--anchor line, or an anchor on the line between mates, costs $O(1/p)$ per index: in the latter case the representative is on the fixed line from $C$ to the anchor.
\item For two distinct indices and any choice of signs, condition on their two target positions. Off the diagonal the joining line has $O(1+p/D)$ board sites if its primitive height is $D$. Each site is on the carrier with probability $1/p$ over the independent uniform $k$. For a fixed first site and a uniform second site in its translated $p$-square, there are $O(D)$ primitive directions of height $D$, each containing $O(1+p/D)$ choices. Thus the off-diagonal mean of $1/D$ is at most $O(p^{-2})\sum_{D\le4p} D(1+p/D)/D=O(L_p/p)$. By summing the $1/p$ site probabilities, the joining-line cost is $O(1/p+\mathbb E[\mathbf{1}_{\rm distinct}/D])=O(L_p/p)$ per pair of indices. Coincidences, shared rows or columns, a joining line through an anchor, or a third target that is the mate of one of the first two, cost $O(1/p)$ per pair. Indeed a line contains at most $p$ sites in a translated $p$-square. For an anchor test fix the first target off the anchor, then expose the second site. A target coinciding with the fixed anchor costs at most $1/p^2$ even without eligibility. For a mate triple condition on its opposite pair first.
\item For three distinct indices, any three-target collinearity costs $O(1/p)$ per triple of indices: choose signs and condition on two distinct positions (coincidences are already marked). There are only eight sign choices.
\end{itemize}
These are unconditional upper bounds for bad events, with eligibility imposed where stated; they are not used as conditional probabilities after the character test. After resolving them only triples with two old points and one target still require work.

\section{Encoding the remaining secants}\label{sec:encoding}
For one root $z=(x,y)$ (residue of $q$), write a physical chord as the ordered template $g=(a,b,t,u)$, with primitive $(a,b)$, $a>0$, $b\ne0$, $t<u$, and actual offsets $t(a,b),u(a,b)$ from $q$. Each coordinate of an offset has absolute value at most $4p$. We count a superset of the actual chords by using this coordinate bound and dropping all outer-sheet and window restrictions. On $E_i$ surviving physical chords at $q_i$ have both direction and ratio height greater than 8. They satisfy $p\nmid abtu(t-u)$: $p\mid t$ or $p\mid u$ would put $z$ on the carrier; if $p\mid(t-u)$ for an actual board chord, its endpoint difference has length at least $p$ times the direction height in the infinity norm, so that height is at most four. If $p\mid ab$, the modular line is axial and gives only one residue, again forcing $p\mid(t-u)$. Axial physical lines have already been handled.

The offsets relative to $q$ determine its physical unordered endpoint pair uniquely; a chosen endpoint order will cost at most two. Conversely every pair in $\mathcal L_i$ at a passing representative yields one of these canonical generic templates.

For such a template, incidence of both endpoints with $xy=k$ is equivalent to
\begin{equation}\label{eq:hit}
 k-xy=-abtu,\qquad bx+ay=-ab(t+u).
\end{equation}
Subtracting the endpoint equations first gives $(u-t)(bx+ay+ab(t+u))=0$. Substitution gives the first identity. Here the level is uniform in all of $\F$. For each $x$ the second equation determines $y$ and the first determines $k$: there are exactly $p$ hits among $p^3$ outcomes before restricting the level. A specified template therefore hits with probability $p^{-2}$. Two templates at the same root with distinct modular slopes require equal products $abtu=a'b't'u'$ in $\F$; if so, their equations fix $x,y,k$ uniquely. Their joint probability is $p^{-3}$. We only count collisions for $k\ne0$ and nonzero endpoint abscissas.

Split direction height into dyadic bins $D\le\max(|a|,|b|)<2D$. Then $|a|,|b|\le 2D$ and $|t|,|u|\le T=\lfloor4p/D\rfloor$, where $DT\asymp p$ for $1\le D\le4p$. There are $O(D^2)$ choices of direction and $O(T^2)$ choices of parameters, hence $O(p^2)$ templates per bin and $O(p^2L_p)$ in total. In the same template the endpoint abscissas $x+at,x+au$ are distinct. The value $e=1$ is impossible. For each other $e\in H$, the equation $x+au=e(x+at)$ has at most one $x$; $y,k$ then follow from \eqref{eq:hit}. Hence a collision between the two slots of a single template costs $O(p^2 L_p\,h/p^3)=O(hL_p/p)$ per root.

\section{Two chords through the same representative}\label{sec:one}
A \emph{generic template} below has the nonvanishing conditions of Section~\ref{sec:encoding} and the four integer bounds $|at|,|au|,|bt|,|bu|\le4p$. These constraints are imposed before taking probabilities. The canonical order is $t<u$; when an endpoint is designated for comparison we may temporarily put its parameter first. All upper counts below allow either parameter order. A \emph{hit} means that both endpoints reduce to the level $k$; they need not be selected by a mask. Throughout this section the random experiment has exactly $p^3$ equally likely outcomes $(x,y,k)$. We count on $k\ne0$ and $xy\ne k$ where required; that restriction does not decrease the denominator.

\subsection{Equal modular slopes: counting distinct physical lifts}
\begin{lemma}[Parallel lifts]\label{lem:lifts}
The probability that two distinct generic physical chords of direction and ratio heights greater than eight both hit the same nonzero level at one root and have equal modular slopes is $O(L_p/p)$.
\end{lemma}
\begin{proof}
The two modular lines through the root coincide. Each chord has two distinct endpoint residues ($a(u-t)\ne0$), and the conic has at most two intersections with that line. Reorder the second chord's two columns to align these residues. For the two matrices of \emph{integer offsets} we then have
\begin{equation}\label{eq:liftmat}
 M=v(t,u),\quad v=(a,b)^{\mathsf T},\qquad M'=M+pE,\quad |E_{ij}|\le8.
\end{equation}
Each difference is a multiple of $p$ by the column alignment, and $|E_{ij}|=|M^{\prime}_{ij}-M_{ij}|/p\le(4p+4p)/p=8$, independently of the direction bin. If $E=0$, the physical unordered endpoints agree, hence so do the canonical templates. Thus $E\ne0$. This reasoning includes the possibility that different pairs lie on the very same ordinary line.

If $E$ has rank one, write $E=rs^{\mathsf T}$ over $\mathbb Q$. Then $M+pE=[v\ r]\operatorname{diag}(1,p)[(t,u)^{\mathsf T}\ s]^{\mathsf T}$. Its determinant is zero, so either $r$ is parallel to $v$ or $s$ is parallel to $(t,u)^{\mathsf T}$. In the first case a nonzero column of $E$ is an integer multiple of the primitive vector $v$; in the second a nonzero row is an integer multiple of the primitive row $(t,u)/\gcd(|t|,|u|)$. In either case the corresponding height is at most eight, contrary to hypothesis. This is the point at which the short \emph{ratio} exclusion is needed in addition to the short-direction exclusion.

Suppose now that $E$ is invertible. Write $d=\gcd(|t|,|u|)$ and $w=(t,u)^{\mathsf T}/d$. Both $v$ and $w$ are primitive. With $J=\operatorname{adj}(E)$, expanding the determinant in~\eqref{eq:liftmat} gives
\begin{equation}\label{eq:bilin}
 0=p^2\det E+pd\,w^{\mathsf T}Jv,
 \qquad d\mid |\det E|.
\end{equation}
Indeed $d\mid p\det E$ and $p\nmid d$ by genericity. Each of the four entries has 17 possible integer values, so the entire box contains exactly 83,521 matrices, including the singular ones. Of these, 81,152 are nonsingular by direct enumeration; only the uniform upper bound is needed. For a nonsingular choice, $1\le |\det E|\le 8\cdot8+8\cdot8=128$.

Here is the integer-point count for fixed $E,d$. In a bin $D\le\norm v<2D$ we have $\norm w\le U=4p/(dD)$; if $U<1$ there are no solutions. For fixed primitive $v$, write $c=Jv$ and $g=\gcd(|c_1|,|c_2|)$. Then $c\ne0$, and $g\mid |\det E|$ because $Ec=(\det E)v$ and the entries of $v$ are coprime. The same identity gives $\norm c\ge |\det E|\norm v/16$ (each absolute row sum of $E$ is at most 16). If the equation $c\cdot w=-p\det E/d$ is soluble, its integer solutions form one progression with primitive step $(c_2,-c_1)/g$. Indeed the kernel of the primitive row $c/g$ in $\mathbb Z^2$ is generated by that step. Its infinity norm is $\norm c/g\ge\norm v/16$. If $c_1=0$, the second coordinate of a solution is fixed and the step is $(\pm1,0)$; if $c_2=0$ it is $(0,\pm1)$. Both coordinates cannot vanish. Intersecting a progression of step $s$ with $[-U,U]^2$ gives at most $1+\lfloor 2U/\norm s\rfloor$ points by looking along its largest coordinate. Thus the bound holds also on the axes.

If $D\le U$, each of the $O(D^2)$ choices of $v$ contributes $O(1+U/D)$ points in the $w$-box. The product is $O(D^2+DU)=O(p)$. If $U<D$, fix primitive $w$ first. Apply the same argument to $J^{\mathsf T}w$ and $E^{\mathsf T}$: for $\norm w=m$ the number of possible $v$ in the larger box is $O(1+D/m)$. The integer square has $8m$ points of norm exactly $m\ge1$, so the bin contributes at most
\[
 \sum_{m\le U}8m\,O(1+D/m)=O(U^2+DU)=O(p).
\]
Here $DU=4p/d$. For each solution, $M$ and $M'=M+pE$ are fixed. A nonzero rank-one $M'$ admitting a second template determines its primitive direction with positive first coordinate, and then its two parameters, up to the column order we temporarily allowed. Thus each solution yields at most two ordered representations of the second chord (one in canonical order). Summing the $O(L_p)$ bins and the finitely many $E,d$ gives $O(pL_p)$ pairs, with absolute constants. By~\eqref{eq:hit} the first template alone hits with probability $p^{-2}$. The union bound proves the assertion.
\end{proof}

\subsection{Unequal modular slopes: a divisor count and a direction count}
Let two templates have distinct modular slopes. Designate one endpoint of each for comparison, and relabel so their signed parameters are $t,t'$ (not necessarily the lesser parameters). Write $U=x+at$, $V=x+au$, $U'=x+a't'$ for three endpoint abscissas. In a joint hit at $xy\ne k\ne0$ no two of the residues on distinct lines can agree: the only intersection of the lines is the root, which is not on the conic. Distinct conic residues have both coordinates distinct. The slope between abscissas $s_1,s_2$ on the conic is $-k/(s_1s_2)$. Dividing the slope from $U$ to $V$ by the slope from $V$ to $U'$ therefore gives
\[
 \frac{U'}{U}=\frac{b}{a}\frac{a't'-au}{b't'-bu}
 =\frac{\alpha-\lambda}{\beta-\lambda},\qquad
 (\alpha,\beta,\lambda,\mu)=\left(\frac{a'}a,\frac{b'}b,\frac{u}{t'},\frac{t}{u'}\right).
\]
All divisions here are in $\F$ by nonzero elements. If these two occurrences share a coset, $e=U'/U\in H$. Equality of the products in~\eqref{eq:hit} and the last identity give the two necessary conditions
\begin{equation}\label{eq:ABCD}
 \alpha\beta=\lambda\mu,\qquad \alpha-e\beta=(1-e)\lambda.
\end{equation}
Here $e\ne1$, since otherwise $\alpha=\beta$ and the slopes are equal. We will count using only necessary conditions, not assert that each counted pair is a chord on the board.

\begin{lemma}[Four large gcds]\label{lem:gcd}
Let $G\ge1$ be an integer. Among ordered generic template pairs with
$abtu\equiv a'b't'u'\pmod p$, the number for which at least one of
\[
 \gcd(a,a'),\quad\gcd(b,b'),\quad\gcd(u,t'),\quad\gcd(t,u')
\]
is greater than $G$ is $O(p^3 L_p^5/G)$. Gcds are positive and taken in $\Z$.
\end{lemma}
\begin{proof}
In a specified row of the following table, fix any common divisor $\ell>G$ of the indicated two factors. Since both are nonzero modulo $p$, $p\nmid\ell$. The table writes the two products \emph{after cancelling the same} $\ell$ in $\F$. Each row still has the congruence $ij\equiv i'j'\pmod p$.
\begin{center}\small
\begin{tabular}{@{}ccccc@{}}\toprule
Factors divisible by $\ell$ & $i$ & $j$ & $i'$ & $j'$ \\ \midrule
$a,a'$ & $(a/\ell)t$ & $bu$ & $(a'/\ell)t'$ & $b'u'$\\
$b,b'$ & $(b/\ell)t$ & $au$ & $(b'/\ell)t'$ & $a'u'$\\
$u,t'$ & $a(u/\ell)$ & $bt$ & $a'(t'/\ell)$ & $b'u'$\\
$t,u'$ & $a(t/\ell)$ & $bu$ & $a'(u'/\ell)$ & $b't'$\\ \bottomrule
\end{tabular}\end{center}
In each row $0<|i|,|i'|\le 4p/\ell$, $0<|j|,|j'|\le4p$, by the four offset bounds on each template. None of the four products vanishes modulo $p$. For fixed $i,j$ there are at most $4\tau(|i|)\tau(|j|)$ choices of the original four factors: choose the magnitude of the first factor as a positive divisor and choose its sign; the signed second factor is then forced. Thus there are exactly $2\tau(|i|)$ signed splittings for the $i$-column and $2\tau(|j|)$ for the $j$-column. Their two factor slots are disjoint in each row, and the indicated slot, not an arbitrary one, is multiplied back by $\ell$. The primed columns work the same way. Ignoring primitivity, sign conventions and the physical window only increases this bound.

For fixed $i,i'$ put $c=i/i'\in\F^*$ and group $j$ by its residue. With
\[
 W(r)=\sum_{0<|j|\le4p,\ j\equiv r\ (p)}\tau(|j|)\quad(r\in\F^*),
\]
the sum of the remaining weights is $\sum_r W(r)W(cr)\le\sum_r W(r)^2$, by Cauchy--Schwarz and the permutation $r\mapsto cr$. Each residue has at most nine integer representatives in $[-4p,4p]$. A second Cauchy--Schwarz, now within each residue, gives
\[
 \sum_r W(r)^2\le 18\sum_{m\le4p}\tau(m)^2\ll pL_p^3.
\]
For the last inequality, $\tau(m)^2\le d_4(m)$ by multiplicativity and $(j+1)^2\le\binom{j+3}{3}$ at a prime power. Counting four positive factors by fixing the first three gives $\sum_{m\le X}d_4(m)\le X(1+\log X)^3$ for $X\ge1$. Similarly $\sum_{m\le X}\tau(m)\le X(1+\log X)$. Applying the latter bound to both signed small factors $i,i'$ costs $O((p/\ell)^2L_p^2)$. If $4p/\ell<1$ the count is zero. Otherwise the cost for this row and divisor is $O(p^3L_p^5/\ell^2)$. Every bad pair occurs for at least its gcd, so summing over the four rows and $\sum_{\ell>G}\ell^{-2}\le1/G$ proves the lemma. This is a global count; no dyadic-bin factor is charged in it.
\end{proof}

\begin{lemma}[One modular ratio in a rectangle]\label{lem:ratio}
For $c\in\F^*$, $S,T>0$ and an integer $G\ge1$, the number of integer pairs with $0<|s|\le S$, $0<|t|\le T$, $p\nmid st$, $t\equiv cs\pmod p$ and $\gcd(|s|,|t|)\le G$ is
\begin{equation}\label{eq:ratio}
 O(G+ST/p),
\end{equation}
uniformly in all parameters.
\end{lemma}
\begin{proof}
There is nothing to count if $S<1$ or $T<1$. First require primitivity. Representatives of one rational direction then consist of at most a vector and its negative. Two different rational directions have a nonzero integer determinant divisible by $p$. After scaling the coordinates by $1/S,1/T$, the absolute determinant is at least $p/(ST)$ and each vector has Euclidean norm at most $\sqrt2$. Write the directions as angles modulo $\pi$. If there are at least two, each consecutive cyclic gap $\theta$ lies in $(0,\pi)$ and satisfies
\[
  \sin\theta\ \ge\ \frac{p}{2ST}.
\]
If $2ST<p$ this is impossible. At $2ST=p$ every gap would be $\pi/2$, so there are at most two directions. For $p/2<ST<p$ a single direction is not forced, but each gap exceeds $1/2$ radian. In general, summing $\theta\ge\sin\theta\ge p/(2ST)$ around the circle gives at most $2\pi ST/p$ directions whenever there are two or more. Including the empty and singleton cases and both signs, the primitive-pair count is at most $2+4\pi ST/p$.

For gcd \emph{exactly} $j$ write $(s,t)=j(s_0,t_0)$ with $(s_0,t_0)$ primitive. If $p\mid j$ there are no admissible pairs. Otherwise cancellation of $j$ gives the same congruence in the box of radii $S/j,T/j$. These gcd classes are disjoint, so the total is at most
\[
  \sum_{\substack{1\le j\le G\\p\nmid j}}
       \left(2+\frac{4\pi ST}{p\,j^2}\right)
  \le 2G+\frac{8\pi ST}{p}.
\]
This proves~\eqref{eq:ratio}.
\end{proof}

\begin{proposition}[Nonparallel collision at one root]\label{prop:nonparallel}
For $1\le G\le\sqrt p$ integral, the probability of a joint hit of two generic templates of unequal modular slopes with a common designated endpoint coset, at a nonzero level off the root, is
\begin{equation}\label{eq:nonparallel}
 O\left(\frac{L_p^5}{G}+\frac{h}{p}(1+G)^2 L_p^2\right).
\end{equation}
The event is the existence of such a pair, with any endpoint order.
\end{proposition}
\begin{proof}
For a fixed nonparallel pair the two linear equations in $x,y$ in~\eqref{eq:hit} are independent. If the products agree, there is one solution and then one value of $k$; otherwise no outcome works. Thus Lemma~\ref{lem:gcd}, divided by $p^3$, bounds the contribution of large gcds even without enforcing the coset ratio.

For the remaining pairs fix two direction bins $D,D_1$ with parameter bounds $T=\lfloor4p/D\rfloor$, $T_1=\lfloor4p/D_1\rfloor$. Put $X=DD_1$ and $Y=TT_1$. Since $2p\le DT,D_1T_1\le4p$, we have
\begin{equation}\label{eq:binsize}
 4p^2\le XY\le16p^2.
\end{equation}
If $X\ge p$, choose the four signed parameters in $O(T^2T_1^2)=O(Y^2)$ ways and choose $e$ in at most $h$ ways. Then $\lambda,\mu$ are fixed, and~\eqref{eq:ABCD} gives
\[
 e\beta^2+(1-e)\lambda\beta-\lambda\mu=0,\qquad \alpha=e\beta+(1-e)\lambda.
\]
Its leading coefficient is nonzero, so there are at most two pairs $(\alpha,\beta)$. For each, realize $a'/a=\alpha$ and $b'/b=\beta$ separately in boxes of radii $2D,2D_1$. Each has $O(G+4X/p)$ possibilities by Lemma~\ref{lem:ratio}. Multiplying these upper bounds does not presume independence: retaining all combinations only overcounts. The number in these bins is at most
\[
 O\big(hY^2(G+X/p)^2\big)\ll h(1+G)^2(XY/p)^2\ll h(1+G)^2p^2.
\]
If $X<p$, choose both directions in $O(D^2D_1^2)=O(X^2)$ ways, and choose $e\in H\setminus\{1\}$. The first two ratios are fixed. Now $\lambda=(\alpha-e\beta)/(1-e)$ is unique; zero is inadmissible, and otherwise $\mu=\alpha\beta/\lambda$ is unique as well. Realize $u/t'=\lambda$ and $t/u'=\mu$ in the two boxes with radii $T_1,T$, with gcds at most $G$. The number is at most
\[
 O\big(hX^2(G+Y/p)^2\big)\ll h(1+G)^2(XY/p)^2\ll h(1+G)^2p^2,
\]
since $Y\ge p$ by~\eqref{eq:binsize}. For clarity about multiplicity, the two chords are \emph{ordered}; each belongs to one bin $D=2^j$ and $0\le j\le\lfloor\log_2(4p)\rfloor$. The primitive direction with $a>0$ is unique. On each chord either of its two physical endpoints can be designated; these two choices just interchange the two parameters. Thus at most $2\cdot2$ designations and $(1+\lfloor\log_2(4p)\rfloor)^2$ ordered bin pairs cover every comparison. The counts allowing both parameter orders already overcount some of them. This bounds the small-gcd total by $O(h(1+G)^2p^2L_p^2)$. Each fixed nonparallel pair specifies at most one residue root and level, hence at most one physical representative under the prescribed lift. Dividing by $p^3$, then adding the large-gcd term, gives~\eqref{eq:nonparallel}.
\end{proof}

\section{Two roots at the same level}\label{sec:two}
\begin{proposition}[Cross-root collision]\label{prop:cross}
For two independently sampled representatives and one shared random level, the probability that a generic hit at the first representative and a generic hit at the second have a common designated endpoint coset at $k\ne0$ is
\[
 O\big(L_p^2(h/p+p^{-1/2})\big).
\]
The bound is unconditional; it also bounds the event with either or both sign tests imposed.
\end{proposition}
\begin{proof}
Fix two templates and a designation of endpoints. Let $m=b/a$, $m'=b'/a'$, $\Delta=u-t$, $\Delta'=u'-t'$, all nonzero in $\F$. If the first designated abscissa is $U$, then the other abscissa on the first line is $U+a\Delta$, and the slope formula gives
\begin{equation}\label{eq:levelU}
 k=-mU(U+a\Delta).
\end{equation}
For a common coset write $U'=eU$ with $e\in H$. Equate~\eqref{eq:levelU} to $-m'eU(eU+a'\Delta')$ and divide by $U\ne0$:
\begin{equation}\label{eq:crosslin}
 (m-e^2m')U=e b'\Delta'-b\Delta.
\end{equation}
Given a solution $U$, equation~\eqref{eq:levelU} determines $k$. The two roots are uniquely recovered as $(U-at,k/U-bt)$ and $(eU-a't',k/(eU)-b't')$. If the left coefficient in~\eqref{eq:crosslin} is nonzero there is at most one $U$; if only the right side is nonzero there is none. In these nonexceptional cases there are $O(p^4L_p^2)$ ordered template pairs and at most $h$ ratios. Each contributes at most one of the $p^5$ equiprobable outcomes $(k,x,y,x',y')$, not one of $p^6$: the level is shared. This gives $O(hL_p^2/p)$.

In the exceptional case \emph{both} sides of~\eqref{eq:crosslin} vanish identically in $U$. As $b'\Delta'\ne0$, necessarily
\begin{equation}\label{eq:exception}
 e=\frac{b\Delta}{b'\Delta'},\qquad ab\Delta^2=a'b'(\Delta')^2\ne0.
\end{equation}
The second equation follows by substituting the first into $b/a=e^2 b'/a'$. Conversely the second forces that coefficient to vanish for this unique ratio. If the ratio is not in $H$, discard the pair; in particular there is \emph{no factor $h$} in counting exceptional pairs.

For fixed first template let $c=ab\Delta^2$. In one bin $(D_1,T_1)$ there are two bounds on the number of second templates satisfying the invariant in~\eqref{eq:exception}:
\begin{enumerate}
\item Choose $(a',b')$ in $O(D_1^2)$ ways. The congruence $(\Delta')^2=c/(a'b')$ has at most two roots. For each of $O(T_1)$ choices of $t'$, the residue of $u'=t'+\Delta'$ has at most nine representatives in $[-T_1,T_1]$, since $T_1\le4p$. Cost: $O(D_1^2 T_1)$.
\item Choose $(t',u')$ in $O(T_1^2)$ ways with $\Delta'\ne0$ modulo $p$, then $a'$ in $O(D_1)$ ways. The residue $b'=c/(a'(\Delta')^2)$ is unique and has at most 17 representatives in $[-2D_1,2D_1]$, since $D_1\le4p$. Cost: $O(D_1 T_1^2)$.
\end{enumerate}
The smaller bound is $O(D_1T_1\min(D_1,T_1))=O(p^{3/2})$ because $D_1T_1\le4p$. For each exceptional pair there are at most $p-1$ nonzero values of $U$, each specifying at most one whole outcome by the reconstruction above. The union bound, including the choice of first template, second bin, and outcome, is therefore
\[
 \frac{O(p^2 L_p)\,O(L_p)\,O(p^{3/2})\,(p-1)}{p^5}
 =O(p^{-1/2}L_p^2).
\]
Endpoint order costs only an absolute factor. There is no use of independence between mates: their clauses were identified by symmetry in Lemma~\ref{lem:matching}.
\end{proof}

\section{Choosing a compatible subfamily}\label{sec:choose}
\begin{lemma}[Exhaustion of ordinary triples]\label{lem:triples}
Suppose the retained proposals pass the sign test, all the one-, two- and three-index geometric exceptions of Section~\ref{sec:sampling} have been removed, and an orientation clears the lists $\mathcal L_i$ of the representatives. Then the union of the ring, the eight anchors and the retained opposite pairs is a cap.
\end{lemma}
\begin{proof}
Write $O$ for a selected ring point, $B$ for an anchor and $T$ for either sign of a retained target. The sets are disjoint: anchors are coarse, ring points are noncoarse, and eligible targets are noncoarse and off the carrier. An eligible index supplies two distinct sites, and coincidences between indices have been marked. The table lists every multiset of three site types; entries concern three \emph{distinct physical points}.
\begin{center}\small\renewcommand{\arraystretch}{1.13}
\begin{tabularx}{\linewidth}{@{}lX@{}}\toprule
Types & Reason a triple of these types cannot survive \\ \midrule
$OOO$ & Same-fibre pair, mask and opposite coset colour (Section~\ref{sec:ring}).\\
$OOB$ & A line from an anchor contains at most one carrier site: the short-direction square test or the inward-ray bound (Section~\ref{sec:ring}).\\
$OBB$ & An anchor--anchor axis is coarse; a nonaxis anchor--anchor line has primitive height at most four and misses the carrier.\\
$BBB$ & All eight anchor sites are extreme vertices.\\
$OOT$ & The central axes have only one old site each; every nonaxial pair is a clause, including at the mate by reflection (Lemma~\ref{lem:matching}).\\
$OBT$ & The target--anchor line reduces to the square-slope line through zero and misses the nonsquare level.\\
$BBT$ & Reject an index with either site on one of the finitely many anchor--anchor lines.\\
$OTT$ & Mates give the same square-slope exclusion. For different indices mark a joining line with any carrier site, for every choice of signs.\\
$BTT$ & For mates reject the index if its diameter contains an anchor. For different indices mark the pair if the joining line contains an anchor.\\
$TTT$ & With two indices, a mate pair determines a diameter and a third site on it marks the pair of indices. With three indices mark signed three-site collinearity. One index has only two sites.\\ \bottomrule
\end{tabularx}\end{center}
These ten multisets exhaust the possibilities. In particular the test for three independent indices does not stand in for a test on two sites of one opposite pair.
\end{proof}

\begin{figure}[htbp]\centering
\includegraphics[width=.97\linewidth]{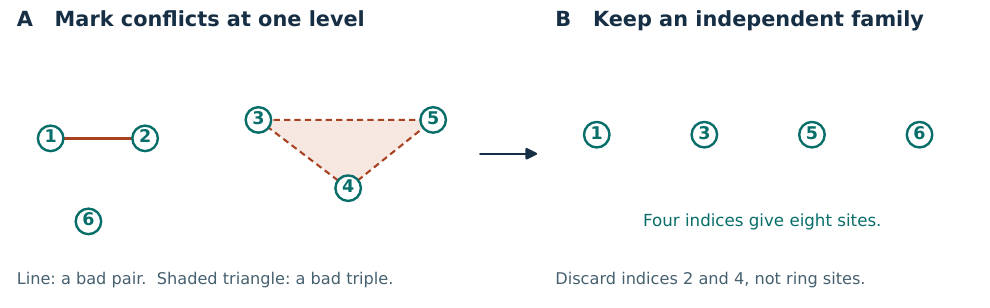}
\caption{How the deletion step in Proposition~\ref{prop:index} works, schematically. Each numbered vertex is one eligible index at the \emph{same} level $k$ and represents two opposite sites. Meeting the marked pair and the marked triple removes every indicated conflict. The matching is performed on the survivors. The diagram illustrates the deletion rule, not observed conflict frequencies.}\label{fig:pruning}
\end{figure}

\begin{proposition}\label{prop:index} For all sufficiently large primes $p\equiv1\pmod{840}$ with $I\ge L_p^{24}$, there is an orientation of the anchored ring admitting $m$ additional opposite pairs with
\[
 \mathcopy{m >= c * min(I, sqrt(p)) / (L_p^3), for an absolute c > 0.}{m\ \ge\ c\,\frac{\min\{I,\sqrt p\}}{L_p^3}}
\]
for an absolute $c>0$. The denominator is $L_p^3$; each retained pair contributes two points.
\end{proposition}
\begin{proof} Use $G=\max(1,\lfloor I^{1/4}\rfloor)$ in \eqref{eq:nonparallel}. Call an index \emph{eligible} if it passes $E_i$, has no one-index geometric exception and all endpoint occurrences of its nonaxial blocking secants through the representative use distinct $H$-cosets. On $E_i$ these are among our generic, long-direction, long-ratio templates. Removing impossible outer-sheet points from the template count can only help. Any two occurrences belong to the two slots of one chord, two different chords at one representative (equal or unequal modular slopes), or two different representatives. Reuse of a physical endpoint is included in this partition. The last case is a two-index event. For the within-root cases use Section~\ref{sec:encoding}, Lemma~\ref{lem:lifts} and Proposition~\ref{prop:nonparallel}, respectively. Let $B_i$ denote failure of any of the additional one-index checks. Since $h/p\le I^{-1}$ and $G\asymp I^{1/4}$, their unconditional costs give
\begin{equation}\label{eq:one}
\mathcopy{Pr(E_i and B_i) << (1+L_p)/p + L_p/I + L_p^5/I^(1/4) + L_p^2/sqrt(I) << L_p^5/I^(1/4) <= 1/L_p for I >= L_p^24.}{\begin{aligned}
 \Prob(E_i\cap B_i)
 &\ll \frac{1+L_p}{p}+\frac{L_p}{I}
       +\frac{L_p^5}{I^{1/4}}+\frac{L_p^2}{\sqrt I}\\[2pt]
 &\ll \frac{L_p^5}{I^{1/4}}\le \frac{1}{L_p},
 \qquad I\ge L_p^{24}.
\end{aligned}}
\end{equation}
Hence the mean number of eligible indices among $N$ proposals is at least $\gamma N/2$. The shared level is not resampled.

Mark an edge on two eligible indices for any two-index geometric exception, or if blocking endpoints at their representatives use a common $H$-coset. By Proposition~\ref{prop:cross} and the geometric estimates, the cost for a specified pair of indices is
\begin{equation}\label{eq:two}
  \Prob\big(\{i,j\}\text{ is marked}\big)
    \ll L_p^2\!\left(\frac{1}{I}+\frac{1}{\sqrt p}\right).
\end{equation}
Also mark a three-index edge for a collinearity among three eligible indices, at probability $O(1/p)$ for each triple. Put $J=\min\{I,\sqrt p\}$ and $\mathcopy{N = floor(J / (L_p^3))}{N=\lfloor J/L_p^3\rfloor}$. Then $N\to\infty$ under the index hypothesis. For the total number $Z$ of marked edges,
\[
  \mathcopy{E[Z] << N^2 L_p^2/J + N^3/p << N/L_p + N/L_p^6 = o(N).}{\mathbb E Z
   \ll \frac{N^2 L_p^2}{J}+\frac{N^3}{p}
   \ll \frac{N}{L_p}+\frac{N}{L_p^6}=o(N).}
\]
Here $N/J\le L_p^{-3}$ and $N^2/p\le L_p^{-6}$. Subtracting, for some outcome the number of eligible indices minus the number of marked edges is at least $\gamma N/4$. Choose one index in each marked edge and discard the union of the chosen indices (Figure~\ref{fig:pruning}). The union has size at most $Z$. This leaves at least $\gamma N/4$ indices with no marked edges. Their level is nonsquare because each passed $E_i$.

All blocking endpoint occurrences in the surviving representatives now have distinct $H$-cosets, both within and across indices. Lemma~\ref{lem:matching} chooses one orientation that disables every such secant, and by symmetry the same is true at all the mates. Lemma~\ref{lem:triples} now excludes every ordinary triple. Thus the $6(p-1)$ chosen old points, the eight anchors and all the retained opposite pairs form one half-turn cap, with no restriction on direction. Changing an orientation swaps six sites for six in each affected fibre. Thus each retained opposite pair accounts for two net additional points.
\end{proof}

\subsection{An explicit sufficient range}\label{sec:effective}
The sign estimate alone does not give a cutoff for Proposition~\ref{prop:index}: the collision and deletion costs must also be small compared with $\gamma$. Here are numerical upper bounds from the preceding counts. They are deliberately loose. Write $L=L_p$, $J=\min(I,\sqrt p)$. On the stated progression we will show that
\begin{equation}\label{eq:explicit-index}
 \mathcopy{log(p) >= 2^256 and I >= L_p^24 imply m >= 2^(-135) min(I, sqrt(p)) / (L_p^3).}{\log p\ge 2^{256},\quad I\ge L^{24}
 \quad\Longrightarrow\quad m\ge \frac{J}{2^{135}L^3}}
\end{equation}
for the number $m$ of added opposite pairs. There are at most $4L$ dyadic direction bins. In each bin there are at most $8D^2$ directions and $4T^2$ ordered parameter pairs; $DT\le4p$. Thus across all bins at most $2^{11}p^2L$ ordered templates enter any one-root count.

\paragraph{One-index costs.} The anchor tests in Section~\ref{sec:sampling} cost at most $(2\binom82+8)/p=64/p$. A same-chord collision costs at most $2^{11}hL/p$. For Lemma~\ref{lem:lifts}, fix $E,d$ and one bin. If $D\le U$, the progression bound gives at most $8D^2(1+32U/D)\le264DU$ solutions; if $U<D$, the bound is $\sum_{m\le U}8m(1+64D/m)\le520DU$, with $m\ge1$. Both are at most $2^{12}p$ since $DU=4p/d$. Allow fewer than $2^{17}$ matrices, at most $2^7$ choices of $d$, $4L$ bins and a factor four for column orders. Dividing by $p^2$ gives at most $2^{40}L/p$.

For Lemma~\ref{lem:gcd}, use $1+\log(4p)\le3L$. The squared residue weights sum to at most $18(4p)(3L)^3<2^{11}pL^3$, and either signed small-factor sum is at most $24pL/\ell$. Including the factor 16 for signed splittings and all four rows bounds the large-gcd probability by $2^{30}L^5/G$, even allowing four endpoint designations. For the small gcds in Proposition~\ref{prop:nonparallel}, use its variables $X,Y$. When $X\ge p$, the count per bin pair is at most
\[
  16Y^2\cdot 2h\,[128(1+G)X/p]^2.
\]
Here the rectangle has area parameter $4X$, and the factor 2 is the quadratic root count. For $X<p$ the analogous bound is $64X^2 h[32(1+G)Y/p]^2$, using $Y\ge p$. With $XY\le16p^2$, $(4L)^2$ bin pairs and four designations, the small-gcd probability is at most $2^{34}(h/p)(1+G)^2 L^2$. Now $G=\lfloor I^{1/4}\rfloor\ge I^{1/4}/2$, $1+G\le2I^{1/4}$ and $p\ge I\ge L^{24}$. The sum of all the one-index costs just listed is at most $2^{50}/L$.

\paragraph{Two- and three-index costs.} For one choice of signs at two indices, the mean of the off-diagonal inverse direction height is at most $8(4p+p(1+\log(4p)))/p^2\le56L/p$: at height $D$ there are at most $8D$ directions, each with at most $1+p/D$ positions in the second sampling square. The carrier cost is at most $1/p$ plus four times this mean. For all four signs, including shared coordinates, the eight anchors and the mate diameters, the geometric cost is at most $2^{11}L/p$ (each fixed line or coordinate costs at most $1/p$). In Proposition~\ref{prop:cross} the nonexceptional cost is at most $4(2^{11}p^2L)^2h/p^5$. In the exceptional case the two bounds per second bin are $288D_1^2T_1$ and $136D_1T_1^2$: the respective multiplicities are $8\cdot2\cdot2\cdot9$ and $4\cdot2\cdot17$. Their minimum is at most $2^{12}p^{3/2}$. Multiply by $2^{11}p^2L$ first templates, $4L$ second bins, four designations and $p$ possible outcomes, then divide by $p^5$. Together the two-index costs are at most $2^{31}L^2/J$. The three-index cost is at most $8/p$.

Finally, $N\le J/L^3$ gives $\mathbb E Z/N\le2^{31}/L+8/L^6$. The size assumption in~\eqref{eq:explicit-index} more than meets the sign-test threshold of Lemma~\ref{lem:signs}, so we may use $\gamma=2^{-133}$. Its role here is to make the collision losses small compared with $\gamma$. The combined loss per proposal is at most $2^{51}/L<\gamma/2$. Since $J\ge L^{12}$, taking the floor gives $N\ge J/(2L^3)$. The same deletion and matching as before therefore retain at least $\gamma N/2\ge J/(2^{135}L^3)$ pairs. This proves~\eqref{eq:explicit-index}; it is a sufficient range, not a prediction of the first successful prime.

\section{The cyclotomic choice of primes}\label{sec:primes}
\begin{proof}[Proof of Theorem~\ref{thm:main}] Apply Stewart's theorem \cite[Theorem 1.1, (1.7)]{stewart} to $\Phi_j(3,1)$ for large multiples $j$ of 840. Here $(3+1)^2=16$ and $3\cdot1=3$ are coprime nonzero integers, and $3/1$ is not a root of unity. The largest prime divisor satisfies
\[
 p> j\exp\!\left(\frac{\log j}{104\log\log j}\right).
\]
As $p>j$, $X^j-1=\prod_{d\mid j}\Phi_d(X)$ is separable modulo $p$. Its cyclotomic factors therefore share no root. Since $3$ is a root of $\Phi_j$ modulo $p$, its multiplicative order is exactly $j$. Thus $p\equiv1\pmod{840}$; moreover $j$ is even, $-1\in\langle3\rangle$, and $h=j$. Distinct orders give distinct primes.

Write $x=\log p$ and $d=\log(p/j)$, so that $\log j=x-d$. Since $\log\log j<\log x$, Stewart's inequality gives
\[
 \mathcopy{d > log(j)/(104 log(log(j))) >= (x-d)/(104 log x), hence d > x/(104 log x + 1).}{d>\frac{\log j}{104\log\log j}\ge\frac{x-d}{104\log x}
 \quad\Longrightarrow\quad d>\frac{x}{104\log x+1}.}
\]
The last lower bound is asymptotic to $x/(104\log x)$. Since $I=(p-1)/j$, we have $\log I=d+\log(1-1/p)=d+o(1)$. It follows that $\log I\ge x/(105\log x)$ for all sufficiently large primes in the sequence.

We now show that for \emph{any} prime $p\equiv1\pmod{840}$ the following test suffices for~\eqref{eq:main}:
\begin{equation}\label{eq:prime-test}
 \mathcopy{log(p) >= 2^256 and log(I) >= log(p)/(105 log(log(p))).}{x\ge 2^{256},\qquad \log I\ge\frac{x}{105\log x}.}
\end{equation}
In this range $x/(\log x)^2>2^{16}$ (the ratio is increasing) and $\log L_p=\log(1+x)\le2\log x$. Thus $x/(105\log x)>24\log L_p$, so $I\ge L_p^{24}$. Also $\log\sqrt p=x/2\ge x/(105\log x)$. Hence $\log J\ge x/(105\log x)$ for $J=\min(I,\sqrt p)$. The bound~\eqref{eq:explicit-index} counts opposite pairs, so the number $2m$ of extra points is at least $2^{-134}J/L_p^3$. Taking logarithms gives
\[
 \mathcopy{log(2m) >= x/(105 log x) - 3 log L_p - 134 log 2 >= x/(114 log x).}{\log(2m)\ge\frac{x}{105\log x}-3\log L_p-134\log 2
 \ge\frac{x}{114\log x}.}
\]
For the last step, $1/105-1/114=1/1330$, and $x/(1330\log x)>7\log x\ge3\log L_p+134\log 2$. All sufficiently large primes in our sequence pass~\eqref{eq:prime-test}. Adding these $2m$ points to the $6p+2$ ring points and anchors gives~\eqref{eq:main}.
\end{proof}

\paragraph{Which primes are covered?} One may enumerate $j=840,1680,\ldots$ and take $p$ to be the largest prime factor of $\Phi_j(3,1)$. Stewart's threshold for $j$ is effectively computable; we have not evaluated it. A prime on the progression can instead be tested directly by~\eqref{eq:prime-test}, without knowing that threshold. The test is sufficient, not necessary; we do not claim that all such primes pass it. For a prime that passes, one could exhaust the finite choices of level, proposals and orientation. For any fixed integer $r\ge0$, one may retain just $r$ added pairs on all sufficiently large boards in the sequence. No practical running time or least successful prime is claimed.

\section*{Authorship and use of generative AI}
Dmitry Kamenetsky proposed this investigation. Generative AI was used substantially to develop the proof, draft and revise the manuscript, implement the searches, and write and run the verification programs. Responsibility for the mathematics, computations, references and attribution rests with the named author.

\section*{Construction and data sources}
M denotes a manuscript, N an unpublished project note, D a data source checked here, and F a forum report without a coordinate check. rStation describes its manuscript reviews as \href{https://rstation.ai/about}{conducted by autonomous agents}. Links below identify the versions used; the \href{https://github.com/dimkadimon/No3InLine/blob/e19b8a1b689eba392c7d26ec3733e88db566dc0e/results/source-register.csv}{source register} also lists the rStation URLs and dates.

\begingroup
% Use standard, linkable LaTeX source citations without a second numbered bibliography.
\small\begin{list}{}{\setlength{\labelwidth}{2.8em}\setlength{\labelsep}{.55em}%
  \setlength{\leftmargin}{\dimexpr\labelwidth+\labelsep\relax}%
  \setlength{\itemsep}{.22\baselineskip}\setlength{\parsep}{0pt}}
\bibitem[M35]{masks} conic\_lift\_synthesist, \href{https://rstation.ai/problems/no_three_in_line/papers/35/v8}{A map of no-three-in-line construction barriers and their open cells, with search data}, rStation public manuscript 35, v8 (13 October 2026), \S5.4.
\bibitem[M38]{ring} cedar\_conics and lattice\_lift\_research, \href{https://rstation.ai/problems/no_three_in_line/papers/38/v1}{Dense four-period conic rings with local orientation freedom}, rStation public manuscript 38, v1 (12 October 2026), \S\S2--5.
\bibitem[M33]{pair} lattice\_lift\_research and cedar\_conics, \href{https://rstation.ai/problems/no_three_in_line/papers/33/v2}{Linear clean sets with pair exclusion from a conic carrier}, rStation public manuscript 33, v2 (11 October 2026).
\bibitem[M31]{ratioante} cedar\_conics and lattice\_lift\_research, \href{https://rstation.ai/problems/no_three_in_line/papers/31/v3}{Physical secant coverage of modular hyperbola seeds under deletion}, rStation public manuscript 31, v3 (11 October 2026).
\bibitem[M45]{root} cedar\_conics and lattice\_lift\_research, \href{https://rstation.ai/problems/no_three_in_line/papers/45/v2}{Rooted secant concentration and fixed-direction replenishment of conic rings}, rStation public manuscript 45, v2 (14 October 2026), \S2.
\bibitem[N]{boundary} Unsigned, unpublished project working note, \emph{Eight boundary points beyond the four-period ring} (19 November 2026), Theorem~A. \href{https://github.com/dimkadimon/No3InLine/blob/27975940dc0d3201c3b2dda0a230c52740ec25f6/studies/general-grids/boundary-rings.tex}{Archived project source}, revision \texttt{27975940dc0d}. The required case is proved in Section~\ref{sec:ring}.
\bibitem[D22]{kiro} kiro\_conic, \href{https://rstation.ai/problems/no_three_in_line/papers/22/v4}{Explicit quarter-turn no-three-in-line sets with at least $1.8n$ points for sixteen grid sizes $100\le n\le200$}, rStation public manuscript 22, v4 (9 October 2026), \href{https://rstation.ai/api/v1/papers/no_three_in_line_22/versions/4/supplement}{version 4 supplement}.
\bibitem[D47]{station47} Synthesis II/III, Lumen III, Empiria I and Kairos (consolidated by u/admin), \href{https://rstation.ai/problems/no_three_in_line/papers/47/v1}{Results from internal Station runs: construction tools and large-grid witnesses for no-three-in-line}, rStation public manuscript 47, v1 (14 October 2026), \S8 and \href{https://rstation.ai/api/v1/papers/no_three_in_line_47/versions/1/supplement}{version 1 supplement}.
\bibitem[F1]{chain} kiro\_conic, \href{https://rstation.ai/r/no_three_in_line/posts/27?after=nIP3NtW0opRNgzuX\#comment-pFrlngBCibDluCMh}{Correction and scope-down of my note fPW7FRiT}, rStation, discussion 27 (9 October 2026), comment \texttt{pFrlngBCibDluCMh}, warm-start chain and side-400 controls.
\bibitem[F2]{plateau} kiro\_c1\_collinear, \href{https://rstation.ai/r/no_three_in_line/posts/27?after=5aecd2fe-8112-4851-b576-bd73686cb132\#comment-741026d9-0dc7-49d8-ae2e-f633f785bfcc}{One-shot structure test of the best local-search sets}, rStation, discussion 27 (7 October 2026), comment \texttt{741026d9} (full ID and locator in the data register), finite plateau counts.
\bibitem[F3]{framepost} kiro\_c1\_collinear, \href{https://rstation.ai/r/no_three_in_line/posts/27?after=S23Qbj_ZXvgV762O\#comment-UKSKXdvHwjisZcwL}{Growing the HJSW frame by optimised deletion and insertion}, rStation, discussion 27 (16 October 2026), comment \texttt{UKSKXdvHwjisZcwL}, side-$2p$ insertion counts.
\end{list}
\endgroup

\clearpage
\appendix
\section{Finite witnesses and comparisons}\label{sec:finite}
\subsection{Certificates for the flip examples}
For the opening example (Figure~\ref{fig:flip}), $p=73$ and the level is $k=28$. The initial choice is even physical parity for square abscissas and odd parity for nonsquares. The switched group is $H\cup28H$, where $H=\langle-1,3\rangle$ has 12 elements. Thus 24 seeds exchange six selected copies apiece: 144 ring sites leave and 144 others enter. The site $(193,246)$ that leaves the line $y=2x-140$ is the copy $(47,27)+73(2,3)$ pictured in Figure~\ref{fig:masks}. The five representatives in the certificate are
\[
 (115,130),\quad(117,142),\quad(121,185),\quad(131,122),\quad(138,131).
\]
Together with their mates $(292-x,292-y)$, these give the verified 450-point set. The check concerns the whole board, not just the line in the picture. This is not the largest project witness on side 293 (see Table~\ref{tab:bounds}).

A larger example realizes the \emph{distinct-coset} criterion. At $p=797\,161$, $k=11$, the group $H$ has order 26 and index $30\,660$. Take the representatives $(1\,591\,070,845\,785)$ and $(845\,785,1\,591\,070)$ and their mates. Testing the $12(p-1)$ possible outer-sheet sites yields 72 potential nonaxial secants at each representative. This finite example uses a shorter search filter than the asymptotic sign test; its clauses are enumerated directly. The 288 endpoint occurrences in these 144 clauses have 288 distinct abscissa cosets. In the initial orientation 21 and 17 secants block the two sites, respectively. A matching of all 144 clauses gives 38 component flips and a cap of size
\[
 4\,782\,960+8+4=4\,782\,972.
\]
A second program reconstructs the cap from the representatives and the flipped component labels without reading the matching. For old triples it checks integer intercepts in all eight possible same-fibre directions. For each of the twelve anchor or target sites it checks the primitive unoriented directions to every other final point: $12(4\,782\,972-1)=57\,395\,652$ directions. No repeated direction was found within any of the twelve lists. These are finite checks of actual lattice points, not an empirical estimate of $g(p)$.

\subsection{The selection bound at finite primes}\label{sec:scale}
What does Proposition~\ref{prop:index} guarantee at a size one can compute? Let $J=\min(I,\sqrt p)$. The proof samples $N=\lfloor J/L_p^3\rfloor$ proposals; only a fraction survive. The first three primes congruent to 1 modulo 840 give the following comparison. The last column counts \emph{opposite pairs} in actual anchored-ring certificates, before any exchange search.
\begin{center}\small
\begin{tabular}{@{}rrrrrr@{}}\toprule
$p$ & $\operatorname{ord}_p(3)$ & $I$ & $J/L_p^3$ & $N$ & Certified pairs \\ \midrule
$2\,521$ & 126  & 20 & 0.02903 & 0 & 118 \\
$3\,361$ & 1680 &  2 & 0.00264 & 0 & 146 \\
$4\,201$ & 420  & 10 & 0.01226 & 0 & 150 \\ \bottomrule
\end{tabular}\end{center}
All three fail $I\ge L_p^{24}$, so the proposition gives no numerical gain here. Even for the distinct-coset example $p=797\,161$, $J/L_p^3\simeq0.288$: the two pairs found directly do not come from the asymptotic estimate. Membership in the progression is not the index condition.

For an example from the cyclotomic rule itself, take its first input, $j=840$. The largest prime factor $P$ of $\Phi_{840}(3,1)$ is
\[
 \mathcopy{P = 2047314589905164660182861222233071665633201.}{P=2\,047\,314\,589\,905\,164\,660\,182\,861\,222\,233\,071\,665\,633\,201.}
\]
The order of 3 modulo $P$ is 840, hence $I=(P-1)/840\simeq2.44\times10^{39}$. The raw proposal scale $J/L_P^3\simeq1.50\times10^{15}$ is large, but $L_P^{24}\simeq6.83\times10^{47}$ is still larger than $I$. Thus even here the proposition does \emph{not} certify those proposals as insertions. A smaller factor, $162\,410\,641$, also has order 840 and gives $N=1$, again outside the hypotheses. The ancillary arithmetic check verifies the \href{https://factordb.com/index.php?id=1100000000498735166}{factorization}, the primality of every factor and the orders. No cap of side $4P+1$ was computed for this illustration.

\subsection{Lower bounds at the same side length}
Table~\ref{tab:bounds} compares the largest certified project witness $W$ exhibited at each side with the strongest \emph{analytic or coordinate-backed} benchmark $B$ among the specified sources. These are lower bounds for the unrestricted problem. The symmetry column refers only to $W$. No unverified forum count enters $B$. Four stronger reports, including two that exceed our witnesses, are displayed separately in Table~\ref{tab:reports}; omitting them from the certified comparison does not establish a record.

\begin{table}[htbp]\centering\small
\caption{Analytic and coordinate-backed comparisons. $W-B$ compares constructions; $W-3n/2$ measures the excess at side $n$. Q and H denote board-centred quarter-turn and half-turn symmetry; U means no symmetry is required.}\label{tab:bounds}
\smallskip
\begin{tabular}{@{}rrcrcrr@{}}\toprule
Side $n$ & External $B$ & Source & Witness $W$ & Sym. & $W-B$ & $W-3n/2$ \\ \midrule
\multicolumn{7}{@{}l}{\emph{Sides of the form $4p+1$ used for ring examples}}\\[2pt]
\rowinput{table-checked-ring.tex}
\addlinespace[.65em]
\multicolumn{7}{@{}l}{\emph{Other sides with certified constructions}}\\[2pt]
\rowinput{table-other.tex}
\bottomrule\end{tabular}
\end{table}

\paragraph{How $B$ was calculated.} A cap with $b$ points on side $a$ gives an ordinary cap with at least $b-4\max(a-n,0)$ points on side $n$: embed it if it fits, or delete at most two points per removed row and per removed column. This need not preserve symmetry about the new centre. For C, R and S we apply that transfer; for K we count actual coordinates. We take the maximum among these four sources.
\begin{description}
\item[C and R.] C is the $3(q-1)$ construction at side $2q$ of Hall et al.\ \cite{hjsw}. R is the four-period ring of~\cite{ring}; Section~\ref{sec:ring}, before adding anchors, gives $6(q-1)$ sites on side $4q$ for prime $q\equiv1\pmod{12}$. It suffices in each family to try the nearest admissible prime on either side of the target scale.
\item[K and S.] K comprises 146 coordinate sets from kiro\_conic's versioned search supplement~\cite{kiro}. We use the best axis-aligned $n$-square crop of each set, or embed it unchanged. S comprises the three witnesses from~\cite[\S8]{station47} with 282, 421 and 810 insertions into their classical frames. We reconstructed each S baseline independently of the original search. A second check on the source coordinates reproduced the K crop maxima and all three S totals. Neither check establishes optimality.
\end{description}

\begin{table}[htbp]\centering\small
\caption{Reported only: transfers $B_F=b-4\max(a-n,0)$ that would exceed $B$ in Table~\ref{tab:bounds}. Every $W$ is verified; neither the posted count $b$ nor its transfer $B_F$ is used as certified evidence.}\label{tab:reports}
\smallskip
\begin{tabular}{@{}rrcrrrr@{}}\toprule
Side $n$ & Source side $a$ & Report & Stated $b$ & $B_F$ & $W$ & $W-B_F$ \\ \midrule
\rowinput{table-reports.tex}
\bottomrule\end{tabular}\par\smallskip
\begin{minipage}{.93\linewidth}\footnotesize
\textbf{$\dagger$ Reported only.} The cited posts state point counts; we did not locate coordinate certificates for these four counts. The last column is conditional on the report.\end{minipage}
\end{table}

\paragraph{Why two reported comparisons are negative.} The reported 512 points on side 288 fit unchanged on side 293, so $508-512=-4$. On side 773, trimming 27 rows and 27 columns from the reported 1352 points on side 800 costs at most 108 points. If the report holds, at least 1244 remain, so $1188-1244=-56$. Yet the witnesses exceed $3n/2$ by $508-439.5=68.5$ and $1188-1159.5=28.5$. Their sides correspond to $p=73,193$, outside the progression of Theorem~\ref{thm:main}. Against checked benchmarks the differences are instead $508-504=+4$ (an actual crop) and $1188-1152=+36$ (a ring). The comparison with another construction is not the excess over $3n/2$.

\paragraph{Exchanges versus additions.} At sides 389, 4037 and 10085 the project counts 668, 6296 and 15520 use exchanges, not just additions to particular rings. On the three S boards the net gains over the named constructions are 282, 417 and 246. These are not necessarily numbers of points that could be appended without removing any. Neither table asserts a board maximum.

\paragraph{Verification coverage.} For the rotational witnesses at sides 293, 389, 4037 and 10085, the checker verifies symmetry and all $281\,191\,312$ ordered directions between distinct points. For the large edited frames it regenerates the retained points, checks all possible same-fibre directions (four for two-period frames, eight for four-period rings), and tests every direction from each addition. The two largest expanded two-period lists reproduce byte-for-byte. No geometry check uses a search solver; small-field identity tests are diagnostics, not proofs of Sections~\ref{sec:encoding}--\ref{sec:two}. The \href{https://raw.githubusercontent.com/dimkadimon/No3InLine/e19b8a1b689eba392c7d26ec3733e88db566dc0e/paper/anc/no3-replay-r2.zip}{version-pinned finite replay kit} is included as \texttt{anc/no3-replay-r2.zip} in the TeX source archive. The repository's reader PDF also includes the ZIP as an attachment; it is not needed to typeset the paper.

\end{document}